\documentclass[11pt,a4paper]{amsart}

\usepackage[utf8]{inputenc}
\usepackage[T1]{fontenc}
\usepackage{lmodern}
\usepackage[a4paper,margin=28mm]{geometry}
\usepackage{amsmath,amssymb,amsthm,mathtools}
\usepackage{microtype}
\usepackage{enumitem}
\usepackage{xcolor}
\usepackage{hyperref}
\usepackage{bookmark}

\definecolor{linkblue}{RGB}{26,65,120}
\hypersetup{
  colorlinks=true,
  linkcolor=linkblue,
  citecolor=linkblue,
  urlcolor=linkblue,
  pdftitle={},
  pdfsubject={Complete proof, intermediate lemmas, references, and sharpness examples},
  pdfauthor={}
}

\DeclareMathOperator{\Bir}{Bir}
\DeclareMathOperator{\Aut}{Aut}

\DeclareMathOperator{\Psaut}{Psaut}
\DeclareMathOperator{\Fix}{Fix}
\DeclareMathOperator{\Exc}{Exc}
\DeclareMathOperator{\dl}{dl}
\DeclareMathOperator{\vdl}{vdl}

\newcommand{\Z}{\mathbb{Z}}
\newcommand{\A}{\mathbb{A}}

\newtheorem{theorem}{Theorem}[section]
\newtheorem{lemma}[theorem]{Lemma}
\newtheorem{proposition}[theorem]{Proposition}
\newtheorem{corollary}[theorem]{Corollary}
\theoremstyle{remark}

\setlist[enumerate]{itemsep=3pt,topsep=6pt}
\setlist[itemize]{itemsep=3pt,topsep=6pt}
\allowdisplaybreaks[2]

\title{On polycyclic groups of birational automorphisms:\\the optimal bound}
\author{Aleksei Golota}

\begin{document}
\maketitle

\begin{abstract}
Let $X$ be an algebraic variety over an algebraically closed field $k$ of zero characteristic. Building on our previous work \cite{GRem}, we show that a virtually polycyclic subgroup $G$ of the birational automorphism group $\Bir(X)$ has virtual derived length $\vdl(G)$ not exceeding $\dim(X)+1$. This follows from the bound $\vdl(N)\leqslant \dim(X)$ for a finitely generated nilpotent subgroup $N$ of $\Bir(X)$. These bounds are optimal in every positive dimension.
\end{abstract}

\section{Introduction}

This paper supersedes the previous work \cite{GRem} of the author. Let us recall the setup. We work over an algebraically closed field $k$ of zero characteristic. Throughout, a variety is an integral separated scheme of finite type over $k$. Let $\Bir(X)$ denote the group of birational automorphisms of a variety $X$. If $G \subset \Bir(X)$ is a virtually polycyclic subgroup, we are interested in estimating the virtual derived length $$\vdl(G) = \min\{\dl(H)\mid H\subset G \mbox{ a solvable subgroup of finite index}\}$$ in terms of the dimension of $X$. The main result of \cite{GRem} established the estimate 
\begin{equation}\label{oldbound}
\vdl(G) \leqslant 2\dim(X)
\end{equation}
for any algebraic variety $X$ of positive dimension; see \cite[Theorem 1.3]{GRem}. For surfaces, this estimate has been improved to 3, see \cite[Theorem 1.4]{GRem}. In general, the precise estimate $\vdl(N) \leqslant \dim(X)$ was known for finitely generated nilpotent subgroups $N$ of biregular automorphism groups (\cite[Theorem 1.6]{Abb23} and \cite[Lemma 2.10]{LU21}). As a corollary, for $G \subset \Aut(X)$ polycyclic one obtains the bound $\vdl(G) \leqslant \dim(X)+1$; it is also sharp in every positive dimension, as shown in \cite[Example 4.3]{GRem}.

The main goal of this note is to strengthen the upper bound $\vdl(G) \leqslant 2\dim(X)$ to the optimal value $\vdl(G) \leqslant \dim(X)+1$, in every positive dimension. The following theorem is our main result.

\begin{theorem}\label{thm:main} Let $X$ be an algebraic variety of dimension $d$ and let $G \subset \Bir(X)$ be a finitely generated virtually nilpotent (respectively, virtually polycyclic) subgroup. Then one has the bound $$\vdl(G) \leqslant d \quad \mbox{(respectively, $\vdl(G) \leqslant d+1$)},$$ and these bounds are optimal for every $d \geqslant 1$.
\end{theorem}

The general strategy of the proof is the same as in \cite{GRem}. Let us briefly outline it, as well as emphasize the crucial improvements. First, Mal'cev's theorem \ref{thm:maltsev} and subadditivity of $\vdl$ for polycyclic groups (Lemma \ref{lem:extension}) allow one to reduce the problem to the case of a finitely generated nilpotent group $N$. Next, we use a general structure theorem for actions of polycyclic groups on median graphs (or CAT(0) cube complexes), due to A.~Genevois \cite{Gen22}. It allows us to apply the pseudo-regularization criterion (Theorem \ref{thm:lureg}), established by A.~Lonjou and Ch.~Urech \cite{LU21}, to the derived subgroups of $N$. In Section \ref{sec:inputs} we briefly recall the necessary definitions and results used in the proofs.

The first major improvement is the existence of a good birational model $\varphi \colon Y \dasharrow X$ such that for some finite index subgroup $G_* \subset G$ after conjugation by $\varphi$ one has the inclusions $$G^{(i)}_* \subset \Psaut^{i}(Y), \quad 0\leqslant i\leqslant d.$$ This is shown in Section \ref{sec:simultaneous-model}. 

The second refinement of the method is presented in Section \ref{sec:fixed-loci}. For a nontrivial normal subgroup $A \triangleleft \Gamma \subset \Bir(X)$ such that $A \subset \Aut(X)$ one can remove the locus of $A$-fixed points from $X$ and obtain a new variety $U$; this operation preserves all codimension conditions satisfied by subgroups of $\Gamma$ (see Lemma \ref{lem:fixed-locus}). Suppose that $A = H$ is a finitely generated nilpotent group and $L\subset \Gamma$ is a finitely generated subgroup. If the virtual derived length of $H$ is greater than the dimensions of the irreducible components of $\Exc_X(s)$, where $s \in S$ for a finite generating set $S$ of $L$, then one can regularize the group $L$ on a suitable birational model of $X$ (see Proposition \ref{prop:regularization}).

Section \ref{sec:nilpotent-bound} contains the proof of the main result, Theorem \ref{thm:main}. The bound $\vdl(N) \leqslant \dim(X)$ for finitely generated nilpotent subgroups of $\Bir(X)$ is obtained by assuming the contrary, passing to a good model and applying the regularization procedure from Proposition \ref{prop:regularization} to obtain a contradiction (see Theorem \ref{thm:nilpotent} below). The bound for polycyclic groups (Theorem \ref{thm:polycyclic}) follows immediately from Theorem \ref{thm:nilpotent}. Finally, Section \ref{sec:sharpness} provides explicit examples of groups that attain the bounds from Theorem \ref{thm:main}.

\medskip

\textbf{AI disclosure.} The author used OpenAI’s ChatGPT to find potential proof strategies, verify computations and arguments, and locate relevant literature. He independently checked the mathematical arguments and prepared the final text, for which he accepts full responsibility.

\medskip

\textbf{Acknowledgement.} The paper was prepared within the framework of the project ``International academic cooperation'', HSE University.

\section{Preliminaries}
\label{sec:inputs}

\subsection{Group-theoretic facts} For a group $G$, define the {\em derived series} by
\[
  G^{(0)}=G,\qquad G^{(i+1)}=[G^{(i)},G^{(i)}].
\]
The {\em derived length} of $G$ is defined as
\[
  \dl(G)=\min\{r \mid G^{(r)}=\{1\}\},
\]
with $\dl(\{1\})=0$, and the {\em virtual derived length} is
\[
  \vdl(G)=
  \min\{\dl(H)\mid H \subset G \mbox{ is a solvable subgroup of finite index}\}.
\]
All groups to which the virtual derived length is applied below are virtually solvable; the ordinary derived length is applied only to solvable subgroups.

First, the virtual derived length is obviously invariant under passing to a subgroup of finite index.

\begin{lemma}
\label{lem:finite-index-invariance}
If $H\subset G$ is a subgroup of finite index, then
\[
  \vdl(H)=\vdl(G).
\]
\end{lemma}

We refer to \cite{Seg83} and \cite[Chapter 13]{DK18} for basic notions and results regarding polycyclic groups. Recall that polycyclic groups are finitely generated; subgroups and quotients of polycyclic groups are polycyclic. Finitely generated nilpotent groups are polycyclic. The relation between the classes of polycyclic and finitely generated nilpotent groups is given by the following fundamental result \cite{Mal}.

\begin{theorem}[A. I. Mal'cev]\label{thm:maltsev} Let $G$ be a polycyclic group. Then $G$ has a subgroup $H$ of finite index such that the commutator subgroup $H'$ is nilpotent.
\end{theorem}

In what follows we will also use residual finiteness of polycyclic groups, see e.g. \cite[Theorem 1.C.1]{Seg83} or \cite[Theorem 13.77]{DK18}.

\begin{theorem}[K. A. Hirsch]\label{thm:hirsch} Virtually polycyclic groups are residually finite.
\end{theorem}

The next lemma is a direct consequence of residual finiteness of polycyclic groups. Suppose that $D \triangleleft G$ is a normal subgroup of a polycyclic group $G$. The lemma allows one to replace a given finite index subgroup $L \subset D$ by another finite index subgroup which is contained in $L$ and obtained by intersecting a finite index subgroup of the ambient group $G$ with $D$.  

\begin{lemma}
\label{lem:absorption}
Let $G$ be a polycyclic group, let $D\triangleleft G$ be a normal subgroup, and let $L\subset D$ be a subgroup of finite index. Then there exists a finite index subgroup $G_1\subset G$ such
that
\[
  G_1\cap D\subseteq L.
\]
\end{lemma}

\begin{proof}
First, since $D$ is finitely generated, one can choose a characteristic subgroup $C\subset D$ of finite index which is contained in $L$. Indeed, there are only finitely
many subgroups of index $m=[D\colon L]$ in $D$. The intersection $C$ of all these subgroups is therefore characteristic, of finite index in $D$, and is
contained in $L$.

Because $C$ is characteristic in $D\triangleleft G$, it is normal in $G$. The quotient group $G/C$ is polycyclic, hence residually finite by Theorem \ref{thm:hirsch}. The subgroup $D/C\subset G/C$ is finite.

By residual finiteness of $G/C$, for each element $a\in D/C\setminus\{1\}$ one can choose a finite quotient group of $G/C$ in which the image of $a$ is non-trivial. Consider the intersection of the kernels of these finitely many quotient homomorphisms. The resulting finite index subgroup $Q_1\subset G/C$ therefore satisfies
\[
  Q_1\cap(D/C)=\{1\}.
\]
Its inverse image $G_1\subset G$ is of finite index and satisfies
\[
  G_1\cap D=C\subseteq L,
\]
as it was to be shown.
\end{proof}

In particular, if one takes $D=G^{(i)}$ in Lemma \ref{lem:absorption}, then
\begin{equation}
\label{eq:derived-absorption}
 G_1^{(i)}\subseteq G_1\cap G^{(i)}\subseteq L.
\end{equation}

The next lemma shows subadditivity of the virtual derived length on the class of virtually polycyclic groups. For the proof, see \cite[Lemma 3.7]{GRem}.

\begin{lemma}
\label{lem:extension}
Let $G$ be a virtually polycyclic group and $D\triangleleft G$ such that $G/D$ is virtually abelian.
Then one has
\[
  \vdl(G)\leqslant\vdl(D)+1.
\]
\end{lemma}

In particular, applying Lemma \ref{lem:extension} successively to the derived series gives the inequalities
\begin{equation}
\label{eq:derived-inequality}
  \vdl(G)\leqslant i+\vdl\bigl(G^{(i)}\bigr)
  \qquad(i\geqslant0).
\end{equation}

\subsection{Abboud's bound for regular actions}

Let us recall the upper bound on the virtual derived length for finitely generated nilpotent subgroups of $\Aut(Y)$, where $Y$ is a quasi-projective variety, see \cite[Theorem~1.6]{Abb23}. 

\begin{theorem}\label{thm:abboud}
If a finitely generated nilpotent group $N$ acts faithfully by regular automorphisms on a quasi-projective variety $Y$, then
\begin{equation}\label{eq:abboud}
  \vdl(N)\leqslant\dim(Y).
\end{equation}
\end{theorem}

If $X$ is an algebraic variety and $G \subset \Aut(X)$ is an arbitrary subgroup, then by \cite[Lemma~2.10]{LU21} there exists a quasi-projective birational model $\varphi \colon Y \dasharrow X$ such that $\varphi^{-1}G\varphi \subset \Aut(Y)$. Therefore, the estimate \eqref{eq:abboud} holds for arbitrary varieties.

\begin{corollary}\label{regularbound} Let $X$ be an algebraic variety and let $N \subset \Aut(X)$ be a finitely generated nilpotent subgroup. Then one has the inequality
\begin{equation}\label{eq:regular-bound}
\vdl(N) \leqslant \dim(X).
\end{equation}
\end{corollary}

\subsection{Genevois's theorem on polycyclic cubical actions}

In what follows we consider orientation-preserving group actions by isometries (of the combinatorial metric) on CAT(0) cube complexes. Recall that a $G$-action is called {\em locally elliptic} if every finitely generated subgroup has a finite orbit, or equivalently, stabilizes a cube. The next result \cite[Theorem~5.11, also Theorem~1.5]{Gen22} describes general (not necessarily orientation-preserving) actions of polycyclic groups on CAT(0) cube complexes.

\begin{theorem}\label{thm:genevois} Let $G$ be a polycyclic group acting on a CAT(0) cube complex. Then there exists a finite index subgroup $Q\subset G$ and a normal subgroup
$E\triangleleft Q$ such that the quotient group $Q/E$ is free abelian, and $E$ is locally elliptic.
\end{theorem}

A finitely generated group $G$ acting locally elliptically and preserving a cubical orientation on a CAT(0) cube complex has a fixed vertex, see e.g. \cite[Proposition 2.3]{LU21}. For polycyclic groups, existence of a fixed vertex is easy to show directly, see \cite[Proposition 3.12]{GRem}.

\begin{proposition}\label{fixedpt} Let $G$ be a polycyclic group acting on a CAT(0) cube complex. If the action of $G$ is locally elliptic and preserves a cubical orientation then there exists a vertex fixed by $G$.
\end{proposition}

\subsection{Lonjou--Urech's cube complexes}

We denote by $\Psaut^{i}(Y)$ the subgroup of birational self-maps of a variety $Y$ that are isomorphisms in
codimension $i$: their exceptional loci, and those of their inverses,
have codimension $>i$. Thus, for $\dim(Y)=d$,
\[
  \Psaut^{0}(Y)=\Bir(Y),\qquad
  \Psaut^{d}(Y)=\Aut(Y).
\]

For $0\leqslant i<d$, A. Lonjou and Ch. Urech constructed oriented CAT(0) cube
complexes $\mathcal C^{i}(Y)$ endowed with natural orientation-preserving
actions of $\Psaut^{i}(Y)$. A subgroup fixing a vertex becomes a subgroup
of $\Psaut^{i+1}(Y')$ after conjugation by an isomorphism in
codimension $i$,
\[
  \varphi\colon Y'\dashrightarrow Y.
\]
Moreover, existence of a bounded orbit implies existence of a fixed vertex. The precise references for the statements we need are \cite[Theorem~1.2, Proposition~2.3, \S4.4, and Proposition~4.17
and its proof]{LU21}.

\begin{theorem}\label{thm:lureg} Let $X$ be an algebraic variety of dimension $d$ and let $G \subset \Psaut^i(X)$ be a subgroup, where $0\leqslant i<d$. Then there exists a pseudo-isomorphism $\varphi \colon Y \dasharrow X$ in codimension $i$ such that $$\varphi^{-1}G\varphi \subset \Psaut^{i+1}(Y)$$ if and only if the action of $G$ on $\mathcal{C}^i(X)$ has a fixed vertex.
\end{theorem}

\section{A good model for the derived subgroups}
\label{sec:simultaneous-model}

First, note that pseudo-isomorphisms in codimension $i$ are closed under composition and
inversion. As a consequence, conjugation by a pseudo-isomorphism in codimension $j$ preserves the property of belonging to $\Psaut^{i}$, whenever $0\leqslant i\leqslant j$.

Suppose that $G \subset \Bir(X)$ is a polycyclic subgroup. The next proposition allows one to construct a single birational model $$\varphi \colon Y\dasharrow X$$ such that, after replacing $G$ by a finite index subgroup $G_*$, for every $i \in \{0,\ldots, d\}$ the $i$-th derived subgroup of $G_*$ belongs to $\Psaut^i(Y)$. To simplify notation, we will identify the subgroups obtained by the successive birational conjugacies and write $G_*^{(i)}$ instead of $\varphi^{-1}G_*^{(i)}\varphi$. 

\begin{proposition}
\label{prop:simultaneous-model}
Let $G\subset\Bir(X)$ be a polycyclic subgroup, where $\dim(X)=d$. Then there exists a finite index subgroup $G_*\subset G$ and a birational model $\varphi \colon Y\dasharrow X$
such that, after conjugating by $\varphi$, one has
\begin{equation}
\label{eq:simultaneous}
  G_*^{(i)}\subset\Psaut^{i}(Y)
  \qquad(0\leqslant i\leqslant d).
\end{equation}
In particular, the subgroup $G_*^{(d)}$ acts on $Y$ by regular automorphisms.
\end{proposition}

\begin{proof}
We will construct pairs $(G_j,Y_j)$, for $j=0,\ldots,d$, such that the subgroup $G_j$ has finite index in $G$ and
\[
  G_j^{(i)}\subset\Psaut^{i}(Y_j)
  \qquad(0\leqslant i\leqslant j).
\]
Start with $G_0=G$ and $Y_0=X$. Suppose that the pair $(G_j,Y_j)$ has been constructed, where $0 \leqslant j<d$. Apply
Genevois's theorem \ref{thm:genevois} to the action
\[
  G_j^{(j)}\curvearrowright\mathcal C^j(Y_j).
\]
It produces a finite index subgroup $Q\subset G_j^{(j)}$ and a locally elliptic normal subgroup $E\triangleleft Q$, with the quotient $Q/E$ abelian. Therefore, $Q'\subseteq E$.

Apply Lemma~\ref{lem:absorption} to the ambient group $G_j$, taking
\[
  D=G_j^{(j)},\qquad L=Q.
\]
We obtain a subgroup $G_{j+1}\subset G_j$ of finite index such that
\[
 G_{j+1}^{(j)}\subseteq Q,
\]
and hence
\[
 G_{j+1}^{(j+1)}\subseteq Q'\subseteq E.
\]

The subgroup $G_{j+1}^{(j+1)}$ is also polycyclic and the action of $G^{(j+1)}_{j+1}$ on $\mathcal C^j(Y_j)$ is locally elliptic. Therefore, by Proposition \ref{fixedpt} this action has a fixed
vertex.

By the Lonjou--Urech pseudo-regularization criterion (Theorem \ref{thm:lureg}), this vertex supplies a
model $Y_{j+1}$ and an isomorphism in codimension $j$,
\[
  \varphi_j \colon Y_{j+1}\dashrightarrow Y_j,
\]
such that, after conjugation by $\varphi_j$, one has
\[
  G_{j+1}^{(j+1)}\subset\Psaut^{j+1}(Y_{j+1}).
\]

For $i\leqslant j$, we have
\[
  G_{j+1}^{(i)}\subseteq G_j^{(i)}.
\]
Since $\varphi_j$ is an isomorphism in codimension $j$, all the previous codimension $i$ properties for $i\leqslant j$ still hold on $Y_{j+1}$ after conjugation by $\varphi_j$. This completes the induction. Taking $G_*=G_d$ and $Y=Y_d$, we obtain the desired good birational model.
\end{proof}

The significance of this construction is that the groups in
\eqref{eq:simultaneous} are the actual subgroups $G_*^{(i)}$. They
are therefore characteristic in the same ambient group $G_*$.

\section{Fixed loci and preservation of codimension bounds}
\label{sec:fixed-loci}

First, recall the following elementary result regarding birational maps \cite[Lemma I.1.14]{Lam26}.

\begin{lemma}\label{lem:maxopen} Let $f \colon X \dasharrow Y$ be a birational map of algebraic varieties. Then there exists a unique pair of maximal open subsets $U \subset X$ and $V \subset Y$ such that the restrictions $f|_{U} \colon U \to V$ and $f^{-1}|_{V} \colon V \to U$ are isomorphisms. 
\end{lemma}

We will denote the maximal open subset $U$ from Lemma \ref{lem:maxopen} by $D_f$ and call it the {\em maximal open isomorphism domain} of $f$. The {\em exceptional set} of $f$, that is, the subset of points $x \in X$ such that $f$ is not a local isomorphism in any neighborhood of $x$, is precisely the complement of $D_f$ in $X$:
\[
  \Exc_X(f)=X\setminus D_f.
\]
In particular, if $g\in\Bir(Y)$ then one has
\[
  g \colon D_g\xrightarrow{\sim}D_{g^{-1}}.
\]

Also, if $a,b\in\Aut(Y)$, then one has the equality
\begin{equation}
\label{eq:domain-conjugacy}
  D_{agb}=b^{-1}(D_g).
\end{equation}

Now, let $Y$ be an algebraic variety and let $\Gamma \subset \Bir(Y)$ be a subgroup. Suppose that $A\triangleleft \Gamma$ is a normal subgroup such that $A \subset \Aut(Y)$. Then we can consider the locus of $A$-fixed points in $Y$ (considered as a closed subscheme with reduced structure):
\[
 \Fix_Y(A)=\bigcap_{a\in A}\{y\in Y \mid a(y)=y\}.
 \]
Assuming that $\Fix_Y(A)$ is a proper closed subset of $Y$, we can consider the open subvariety $U = Y\setminus \Fix_Y(A)$. The next lemma says that the operation of removing the fixed locus of the normal subgroup $A$ preserves all codimension $i$ conditions satisfied on $Y$ by subgroups of $\Gamma$.

\begin{lemma}
\label{lem:fixed-locus}
Suppose that
\[
  A\triangleleft\Gamma\subset\Bir(Y),
  \qquad A\subset\Aut(Y).
\]
Let us consider the subsets
\[
  F=\Fix_Y(A), \qquad U=Y\setminus F.
\]
If $U\neq\varnothing$, then every $g\in\Gamma$ satisfies
\begin{equation}
\label{eq:partial-invariance}
  g(D_g\cap U)=D_{g^{-1}}\cap U,
\end{equation}
and
\begin{equation}
\label{eq:exc-restriction}
  \Exc_U(g|_U)=\Exc_Y(g)\cap U.
\end{equation}
In particular, restriction to $U$ preserves every codimension $i$
condition satisfied by a subgroup of $\Gamma$.
\end{lemma}

\begin{proof}
First, the subset $F$ is closed: each individual fixed locus is closed because
$Y$ is separated, and an intersection of closed sets is closed.

Fix an element $g\in\Gamma$ and take some $a\in A$. By normality of $A$ one has
\[
  b=gag^{-1}\in A\subset\Aut(Y).
\]
The equality $ga=bg$, together with \eqref{eq:domain-conjugacy}, gives
\[
  a^{-1}(D_g)=D_{ga}=D_{bg}=D_g.
\]
Thus the open subset $D_g \subset Y$ is $A$-invariant. On this domain, the conjugation relations $g^{-1}Ag = A$ are
identities of morphisms. It follows that
\[
  x\in F\quad\Longrightarrow\quad g(x)\in F
  \qquad(x\in D_g).
\]
Indeed, for each $a\in A$ the element $g^{-1}ag$ belongs to $A$, so
if $x\in F\cap D_g$, then
\[
  a(g(x))=g\bigl((g^{-1}ag)(x)\bigr)=g(x).
\]
Applying the same argument to $g^{-1}$ gives the converse. Since $g \colon D_g\to D_{g^{-1}}$ is an isomorphism, this proves \eqref{eq:partial-invariance}.

Equation~\eqref{eq:partial-invariance} shows that $D_g\cap U$ is
contained in the maximal isomorphism domain of the restricted
birational map on $U$. Conversely, any isomorphism between open
subsets of $U$ is also an isomorphism between open subsets of $Y$.
Thus that maximal domain is exactly $D_g\cap U$, proving
\eqref{eq:exc-restriction}. Finally, intersecting a closed subset with an open subset cannot
increase its dimension, while $\dim U=\dim Y$. Therefore every
previously valid codimension bound remains valid on $U$.
\end{proof}

Note that the fixed locus $F$ may contain divisors. Equation~\eqref{eq:exc-restriction} is what makes its removal
compatible with all the codimension bounds.

Next, we consider the case of a subgroup $\Gamma \subset \Bir(Y)$ containing a finitely generated nilpotent normal subgroup $H\triangleleft \Gamma$ that consists of regular automorphisms of $Y$. Let $L$ be a finitely generated subgroup of $\Gamma$ and let $S$ be a finite symmetric generating set of $L$. Assuming that the virtual derived length of $H$ is greater than the dimensions of the irreducible components of $\Exc_Y(s)$ for every $s \in S$, we show that the subgroup $L$ can be regularized on a variety $U \subseteq Y$.

\begin{proposition}
\label{prop:regularization}
Suppose that
\[
  \Gamma\subset\Bir(Y),\qquad
  H\triangleleft\Gamma,\qquad
  H\subset\Aut(Y),
\]
where the subgroup $H$ is finitely generated and nilpotent.

Let $L\subset\Gamma$ be a finitely generated subgroup. Choose a finite symmetric
generating set $S$ for $L$, and suppose that the subset
\[
  B=\bigcup_{s\in S}\Exc_Y(s)
\]
has dimension at most $b$, where $b\in \mathbb{Z}_{\geqslant 0}$. If $\vdl(H)>b$, then there exists a nonempty open subset $U\subseteq Y$ such that:
\begin{enumerate}
  \item $L\subset\Aut(U)$;
  \item every codimension $i$ condition previously satisfied by a subgroup of $\Gamma$ is preserved on $U$.
\end{enumerate}
\end{proposition}

\begin{proof}
If $B=\varnothing$, one can take $U=Y$. Assume that $B\neq\varnothing$. The domain calculation from the proof of Lemma~\ref{lem:fixed-locus}, now applied to
$H$, shows that the domain $D_s$ is $H$-invariant for every $s \in S$. Therefore, the subset $B$ is also $H$-invariant.

Let $B_1,\ldots,B_r$ be the reduced irreducible components of $B$. Pass to a finite index subgroup $H_1\subset H$ that preserves each component. For
each $j \in \{1,\ldots, r\}$, consider the image
\[
  \rho_j(H_1)\subset\Aut(B_j).
\]
This image is a finitely generated nilpotent group, and its action is faithful by definition.

By the estimate \eqref{eq:regular-bound}, one has
\[
  \vdl\bigl(\rho_j(H_1)\bigr)\leqslant\dim(B_j)\leqslant b.
\]
Choose a finite index subgroup of each image whose derived length is at most $b$. Then consider the intersection of their inverse images in $H_1$. We obtain a
finite index subgroup $H_2\subset H$ such that $H_2^{(b)}$ fixes every component $B_j$, and hence all of $B$, pointwise.

Next, choose a characteristic subgroup of finite index $H_0\subset H$ contained in $H_2$, and put
\[
  A=H_0^{(b)}.
\]
Then:
\begin{itemize}
  \item the subgroup $A$ fixes the subset $B$ pointwise;
  \item $A$ is characteristic in $H$, hence normal in $\Gamma$;
  \item $A\neq \{1\}$, because otherwise the finite index subgroup $H_0$ would have derived length at most $b$, contradicting the assumption $\vdl(H)>b$.
\end{itemize}

Since the action of $A$ on $Y$ by automorphisms is faithful, the fixed locus
\[
  F=\Fix_Y(A)
\]
is a proper closed subset of $Y$. It contains $B$ by construction. Thus the open set
\[
  U=Y\setminus F
\]
is nonempty and disjoint from $B$.

Apply Lemma~\ref{lem:fixed-locus} to the normal subgroup $A\triangleleft\Gamma$. Then all codimension bounds satisfied by subgroups of $\Gamma$ are preserved on $U$. Moreover, for every $s\in S$ one has 
\[
  U\subseteq D_s\cap D_{s^{-1}},
\]
because the generating set $S$ is symmetric and $U\cap B=\varnothing$.
Equation~\eqref{eq:partial-invariance} therefore gives
\[
  s \colon U\xrightarrow{\sim}U.
\]
Thus every generator of $L$ acts regularly on $U$, proving the inclusion $L\subset\Aut(U)$.
\end{proof}

Note that the case $b=0$ is also included: the bad locus is a finite set, a
finite index subgroup fixes it pointwise, and $A=H_0^{(0)}=H_0$.

\section{The optimal bounds for nilpotent and polycyclic groups}
\label{sec:nilpotent-bound}

In this section we prove the upper bounds from the main Theorem \ref{thm:main}. First, we settle the case of a virtually nilpotent group.

\begin{theorem}
\label{thm:nilpotent}
Let $N\subset\Bir(X)$ be a finitely generated virtually nilpotent subgroup, where $\dim(X)=d$. Then one has
\[
  \vdl(N)\leqslant d.
\]
\end{theorem}

\begin{proof} Passing to a subgroup of finite index, we may assume that $N$ is finitely generated nilpotent. Suppose, for a contradiction, that
\[
  \vdl(N)>d.
\]

By Proposition~\ref{prop:simultaneous-model} one can replace $N$ by a finite index subgroup and choose
a birational model $Y$ on which
\[
  N_i:=N^{(i)}\subset\Psaut^{i}(Y)
  \qquad(0\leqslant i\leqslant d).
\]
In particular, the subgroup $N_d$ acts on $Y$ regularly. By the inequality \eqref{eq:derived-inequality}, one has
\[
  \vdl(N)\leqslant i+\vdl(N_i).
\]
Our assumption $\vdl(N)>d$ therefore implies the inequalities
\begin{equation}
\label{eq:strict-derived-bound}
  \vdl(N_i)>d-i\qquad(0\leqslant i\leqslant d).
\end{equation}

We now descend from $i=d$ to $i=1$. Take $Y_d = Y$. At a given step, suppose that the subgroup $N_i$
acts regularly on the current birational model $Y_i$ and all the conditions
\[
  N_j\subset\Psaut^{j}(Y_i)
\]
still hold, for $0\leqslant j\leqslant i$.

Choose a finite symmetric generating set for $N_{i-1}$. Since
\[
  N_{i-1}\subset\Psaut^{i-1}(Y_i),
\]
the exceptional locus of every generator of $N_{i-1}$ has codimension $>i-1$,
hence dimension at most $d-i$. Their finite union therefore has
dimension at most $d-i$.

Next, apply Proposition~\ref{prop:regularization} with
\[
  \Gamma=N,\qquad H=N_i,\qquad L=N_{i-1},\qquad b=d-i.
\]
Indeed, its hypotheses are satisfied:
\begin{itemize}
  \item the subgroup $N_i$ is finitely generated and nilpotent;
  \item it is normal in $N$, being a derived subgroup;
  \item $N_i$ acts regularly on $Y_i$ by the induction assumption;
  \item the virtual derived length of $N_i$ exceeds $d-i$, by
  \eqref{eq:strict-derived-bound}.
\end{itemize}
The proposition produces a nonempty open subset $Y_{i-1} \subset Y_i$ on which $N_{i-1}$ acts
regularly and all previous codimension conditions remain valid.

Thus the descending induction continues. After its final step, the entire group $N=N_0$ acts faithfully by regular automorphisms on a $d$-dimensional variety $Y_0$. Applying \eqref{eq:regular-bound} gives
\[
  \vdl(N)\leqslant d,
\]
contradicting the initial assumption. Therefore, one has the inequality $\vdl(N) \leqslant d$.
\end{proof}

Next, the case of polycyclic groups follows from Theorem \ref{thm:nilpotent}.

\begin{theorem}
\label{thm:polycyclic}
If $X$ is a $d$-dimensional algebraic variety and $G\subset\Bir(X)$ is a virtually polycyclic subgroup, then
\[
 \vdl(G)\leqslant d+1.
\]
\end{theorem}

\begin{proof}
We can assume $G$ to be polycyclic. By Mal'cev's theorem \ref{thm:maltsev}, one can choose a finite index subgroup $H\subset G$ whose
commutator subgroup
\[
  N=H'
\]
is nilpotent. It is finitely generated because $H$ is polycyclic.

Theorem~\ref{thm:nilpotent} gives the estimate
\[
  \vdl(N)\leqslant d.
\]
Since the quotient $H/N$ is abelian, Lemma~\ref{lem:extension} gives
\[
  \vdl(H)\leqslant\vdl(N)+1\leqslant d+1.
\]
Finally, since $H$ has finite index in $G$, one has
\[
  \vdl(G)=\vdl(H),
\]
which completes the proof.
\end{proof}

\section{Explicit examples in every dimension}
\label{sec:sharpness}

To prove optimality of the bounds in Theorem \ref{thm:main}, we construct for every $d\geqslant 1$ a finitely generated nilpotent subgroup $N_d \subset \Aut(\A^d_k)$ such that $\vdl(N_d)=d$, and a polycyclic subgroup $G_d \subset \Aut(\A^d_k)$ with $\vdl(G_d)=d+1$. Here $k$ is the fixed algebraically closed field of characteristic zero. The construction given below is a slightly simplified version of \cite[Example 4.3]{GRem}; in particular, here one has $G_d/N_d \cong \mathbb{Z}$. 

Set
\[
  u=1+\sqrt2,\qquad
  R=\Z[u]=\Z\oplus\Z u,\qquad
  w_i=2^{i-1}.
\]
We have
\[
  u^2=2u+1,\qquad u^{-1}=u-2,
\]
so that multiplication by $u$ is an automorphism of the additive group of the ring $R$. Fix an embedding of $\mathbb{Q}(\sqrt 2)$ into $k$.

For $a\in R$, let us define
\[
  s_i(a)\colon \quad x_i\longmapsto x_i+a\prod_{j<i}x_j,
\]
with all other coordinates fixed and the empty product being equal to $1$. Define
\[
  \mathrm{diag}(x_1,\ldots,x_d)=(u^{w_1}x_1,\ldots,u^{w_d}x_d),
\]
and put
\begin{equation}
\label{eq:example-group}
 G_d=\langle \mathrm{diag}, s_1(1),\ldots,s_d(1)\rangle \subset \Aut(\mathbb{A}_k^d).
\end{equation}

Let us show that the group $G_d$ is polycyclic. From the relation $w_i-\sum_{j<i}w_j=1$ it follows that
\begin{equation}
\label{eq:diagonal-conjugation}
  \mathrm{diag}\circ s_i(a)\circ \mathrm{diag}^{-1}=s_i(ua).
\end{equation}

We define
\[
  N_d=\langle s_i(a) \mid a\in R,\ 1\leqslant i\leqslant d\rangle.
\]
Since $s_i(a+b)=s_i(a)s_i(b)$ and $R=\Z\oplus\Z u$, one has
\[
  N_d=\langle s_i(1), s_i(u) \mid 1\leqslant i\leqslant d\rangle.
\]
Thus $N_d$ is a finitely generated subgroup of $G_d$. Equation~\eqref{eq:diagonal-conjugation}
and the fact that $u$ is a unit show that $\mathrm{diag}$ normalizes $N_d$. Also one has
\[
  s_i(u)=\mathrm{diag}\circ s_i(1)\circ\mathrm{diag}^{-1},
\]
and therefore,
\[
  G_d=N_d\rtimes\langle \mathrm{diag}\rangle.
\]
Indeed, the intersection of these subgroups is trivial: elements of $N_d$ act on $x_1$ by
translations, whereas $\mathrm{diag}^k$ acts by multiplication by $u^k$, which
equals $1$ only for $k=0$.

To prove that the subgroup $N_d$ is nilpotent, assign to the variable $x_i$ weight $w_i$. Let $V$ be
the finite-dimensional $k$-vector space spanned by monomials of
weighted degree at most $w_d$.

Each map $s_i(a)$ and its inverse preserves the space $V$. Under inverse pullback,
it acts as the identity plus an operator strictly lowering the weighted
degree, because the added monomial has weight
\[
  \sum_{j<i}w_j=w_i-1.
\]
Ordering a monomial basis by weight therefore provides a unitriangular
representation for the group $N_d$. This representation is faithful, since $x_1,\ldots, x_d \in V$. Hence, the group $N_d$ is finitely generated nilpotent.
Its extension $G_d$ by the cyclic group $\langle \mathrm{diag}\rangle$ is
polycyclic.

Now let us compute the virtual derived lengths of $N_d$ and $G_d$. Since the group $N_d$ consists of triangular maps
\[
  x_i\longmapsto x_i+f_i(x_1,\ldots,x_{i-1}),
\]
its $r$-th derived subgroup fixes $x_1,\ldots,x_r$. Indeed, if a subgroup fixes the variables $x_1,\ldots,x_r$, its action on
$x_{r+1}$ is by translations with coefficients in the fixed ring $k[x_1,\ldots,x_r]$. These translations commute, so the commutator
subgroup also fixes $x_{r+1}$. As a consequence, one obtains $N_d^{(d)}=\{1\}$, which implies $G_d^{(d+1)}=\{1\}$.

Let $H\subset G_d$ be a subgroup of finite index. Choose $m>0$ such that the elements
\[
  \mathrm{diag}^m,\qquad s_i(1)^m=s_i(m)
\]
belong to $H$ for every $i$. For example, $m=[G_d\colon H]!$ suffices. Using the convention $[a,b]=aba^{-1}b^{-1}$, one obtains from \eqref{eq:diagonal-conjugation} the relation
\[
  [\mathrm{diag}^m, s_i(m)]=s_i\bigl(m(u^m-1)\bigr).
\]
Set $t=m(u^m-1)\neq0$. Thus
\[
  s_i(t)\in H'\qquad(1\leqslant i\leqslant d).
\]

Define $T_i^{(0)}=s_i(t)$ and recursively, for $0\leqslant r\leqslant d-2$ and $r+2\leqslant i\leqslant d$,
\[
  T_i^{(r+1)}=[T_i^{(r)},T_{r+1}^{(r)}].
\]
A direct calculation gives the relations
\begin{equation}
\label{eq:iterated-shears}
  T_i^{(r)} \colon\quad
  x_i\longmapsto x_i+t^{2^r}\prod_{j=r+1}^{i-1}x_j
  \qquad(0\leqslant r\leqslant d-1,\ r+1\leqslant i\leqslant d),
\end{equation}
with all other coordinates fixed. Note that at the $r$-th stage the map $T_{r+1}^{(r)}$ translates
$x_{r+1}$ by $c=t^{2^r}$, while the map $T_i^{(r)}$ adds
\[
  c\,x_{r+1}\prod_{j=r+2}^{i-1}x_j
\]
to $x_i$. Their commutator therefore adds
\[
  c^2\prod_{j=r+2}^{i-1}x_j,
\]
which proves the recursion.

Also, by induction one has $T_i^{(r)}\in H^{(r+1)}$. In particular,
\[
  T_d^{(d-1)}\colon\quad x_d\longmapsto x_d+t^{2^{d-1}}
\]
is a nontrivial element of $H^{(d)}$. Therefore, one has $\dl(H)\geqslant d+1$. For $d=1$ the initial commutator
$s_1(t)\in H'$ is already a nonzero translation.

Together with the upper bound, this proves the equality $\dl(H)=d+1$ for every subgroup $H\subset G_d$ of finite index. Thus, one has $\vdl(G_d) = d+1$. Since $G_d/N_d \cong \mathbb{Z}$, Lemma \ref{lem:extension} and the identity $N_d^{(d)} = \{1\}$ imply $$d = \vdl(G_d)-1\leqslant \vdl(N_d) \leqslant \dl(N_d) \leqslant d.$$ Therefore, one obtains $\vdl(N_d) = d$.

\medskip

\flushleft{\address{National Research University Higher School of Economics,\\
International Laboratory of Mirror Symmetry and Automorphic Forms, Faculty of Mathematics, \\
Usacheva St. 6, Moscow 119048, Russia; \\
also\\
Steklov Mathematical Institute of Russian Academy of Sciences, Moscow, Russia \\
8 Gubkina St., Moscow 119991, Russia \\}}
\email{\texttt{agolota@hse.ru}}

\end{document}